\documentclass[12pt]{amsart}
\usepackage{amssymb,amsmath,amsthm,mathrsfs,multirow,xcolor,framed,url}
\usepackage[pdftex,
        pdfauthor={Titus Pavlovic},
         pdftitle={On the Theta functions of some sublattices of the Niemeier lattice with root system $A_1^{24}$},
         pdfsubject={MATHEMATICS},
         pdfkeywords={},
         pdfproducer={Latex with hyperref},
         pdfcreator={pdflatex}]{hyperref}
\usepackage[english]{babel}
\usepackage[T1]{fontenc} 
\usepackage[utf8]{inputenc} 
\usepackage{graphicx} 
\usepackage{color}  
\usepackage{amsmath} 
\usepackage{amssymb} 
\usepackage{tabularray}
\usepackage{enumerate} 
\usepackage{url} 
\usepackage[center]{caption}  
\usepackage{subfigure} 
\usepackage{longtable} 
\usepackage{paralist} 
\usepackage{lmodern}
\usepackage{amsthm} 
\usepackage{hyperref} 
\usepackage{bbm}
\usepackage{mathtools}
\usepackage{amsthm}
\usepackage{wrapfig} 
\numberwithin{equation}{section} 
\usepackage{latexsym} 
\usepackage{tikz} 
\usepackage[toc,page]{appendix}
\usepackage{tabularx} 
\usepackage{booktabs}
\usepackage{algorithm} 
\usepackage{color} 
\usepackage{stmaryrd} 
\usepackage{float}
\usepackage{makecell}
\usepackage{placeins}
\usepackage{xurl}
\newtheorem{theorem}{Theorem}[section]
\newtheorem{lemma}[theorem]{Lemma}
\newtheorem{cor}[theorem]{Corollary}

\newtheorem{prop}[theorem]{Proposition}

\theoremstyle{definition}
\newtheorem{definition}[theorem]{Definition}
\newtheorem{example}[theorem]{Example}

\theoremstyle{remark}
\newtheorem{remark}[theorem]{Remark}

\numberwithin{equation}{section}

\newcommand\nutwid{\overset {\text{\lower 3pt\hbox{$\sim$}}}\nu}

\newcommand\Z{\mathbb{Z}}

\newcommand{\genlegendre}[4]{%
  \genfrac{(}{)}{}{#1}{#3}{#4}%
  \if\relax\detokenize{#2}\relax\else_{\!#2}\fi
}

\allowdisplaybreaks

\newcommand{\beqs}{\begin{equation*}}
\newcommand{\eeqs}{\end{equation*}}
\newcommand{\beq}{\begin{equation}}
\newcommand{\eeq}{\end{equation}}

\DeclareMathOperator{\ord}{ord}

\begin{document}
\title[Theta functions of sublattices of the Niemeier lattice with root system $A_1^{24}$]{On some sublattices of the Niemeier lattice with root system $A_1^{24}$ and their Theta functions}
\date{August 2026}
\author{Titus Pavlovic}
\address{Titus Pavlovic. Faculty of Mathematics and Natural Sciences, Department of Mathematics and Computer Science, Division of Mathematics, University of Cologne, Weyertal 86 -- 90, 50931, Cologne, Germany}
\email{tpavlov1@smail.uni-koeln.de}



\begin{abstract}
We explicitly compute the fixed -- point sublattices of the Niemeier lattice with root system $A_1^{24}$ that are invariant under an element of the largest Mathieu group $M_{24}$ and prove a connection between their theta functions and the theta functions of fixed -- point sublattices of the Leech lattice.
\end{abstract}

\maketitle
\section{Introduction and Statement of Results}\label{sect1}

Let $M_{24}$ be the largest Mathieu group. For any element $g\in M_{24}\subset S_{24}$, let 
\begin{equation}\label{eq1}
g=(U_1)(U_2)\dots(U_{2k_g})
\end{equation}
be its cycle decomposition, where $U_j$, $1\leq j\leq 2k_g$, are subsets of $\{1,2,\dots, 24\}$ and $(U_j)$ are certain cyclic permutations on $U_j$. 

The conjugacy class $[g]$ of $g$ may be written as the cycle shape $[g]=n_1n_2\cdots n_{2k_g}$, where $n_j$ is the cardinality of $U_j$, see Table \ref{Table1}, \cite[p. 6]{Borcherds}, \cite[pp. 153 -- 154]{Kondo}. Let 
\[
\chi_g\coloneqq \vert\{ j\vert 1\leq j\leq 2k_g, n_j=1\}\vert
\]
be the number of cycles of length $1$.

Let $\tau\in \mathbb{H}$, $q\coloneqq e^{2\pi i\tau}$ and let
\[
\eta(\tau)\coloneqq q^{\frac{1}{24}}\cdot \prod_{n=1}^\infty (1-q^n)
\]
be the Dedekind $\eta$ -- function. The \emph{$\eta$ -- product $\eta_g$ of $g$} is defined by
\[
\eta_g(\tau)\coloneqq  \prod_{j=1}^{2k_g}\eta(n_j\tau),
\]
which is a cusp form of weight $k_g$ with some level and character, \cite{Dumm}, \cite[p. 6]{Borcherds}.

The extended binary Golay code $\mathcal{G}_{24}$ is a doubly even, self -- dual, linear code in $\mathbb{F}_2^{24}$. It consists of one codeword of weight $0$ (the zero -- codeword $\mathbf{0}\coloneqq (0, \dots, 0)$), $759$ codewords of weight $8$ and their $759$ complements of weight $16$, $2576$ codewords of weight $12$ and one codeword of weight $24$ (namely $\mathbf{1}\coloneqq (1,\dots,1)$), \cite[pp. 57 -- 60]{Ebeling}, \cite[p. 157]{Kondo}.
The lattice associated with $\mathcal{G}_{24}$ via\footnote{We regard the components of $c$ as real numbers $0$ and $1$ rather than elements of $\mathbb{F}_2$, \cite[p. 131]{ConwaySlone}, \cite[p. 11]{Ebeling}.}
\begin{equation}\label{defn}
\frac{1}{\sqrt{2}}\left\{c+2z\big\vert c\in \mathcal{G}_{24}, z\in \Z^{24}\right\}
\end{equation}
is an even, integral, positive -- definite and unimodular lattice of rank 24, namely the Niemeier lattice $N(A_1^{24})$ with root system $A_1^{24}$, \cite[pp. 11 -- 12, 94]{Ebeling}. Its roots, i.e. vectors $x$ with $x^Tx=2$, are the $48$ vectors
\[
\pm\sqrt{2}e_i, \hspace{0.5cm}1\leq i\leq 24,
\]
where $e_i$ is the $i$ -- th vector of the standard basis $\{e_1, \dots, e_{24}\}$ of $\mathbb{R}^{24}$.
Since $M_{24}$ acts as isometries on $N(A_1^{24})$, we may consider the \emph{fixed -- point sublattice}
\begin{align}\label{eqs4}
L^{N(A_1^{24}), g}&\coloneqq \left\{x\big\vert x \in N(A_1^{24}), gx=x\right\}\nonumber\\
&=\frac{1}{\sqrt{2}}\left\{c+2z\big\vert c\in\mathcal{G}_{24}, gc=c, z\in \Z^{24}, gz=z\right\}
\end{align}
\emph{of $N(A_1^{24})$ that is invariant under $g$}, where $g\in M_{24}$. Then $L^{N(A_1^{24}), g}$ is an even, integral and positive -- definite lattice of rank $2k_g$. 

We will explicitly compute $L^{N(A_1^{24}), g}$, where $g\in M_{24}$, in Section \ref{sec2}.
\begin{remark}
\begin{enumerate}
\item We call 
\[
\mathcal{G}_{24, g}\coloneqq \left\{c\big\vert c\in\mathcal{G}_{24}, gc=c\right\}
\]
the \emph{fixed -- point subcode of $\mathcal{G}_{24}$ that is invariant under $g$}. Its structure is given by Table 1 of \cite[pp. 157 -- 158]{Kondo}, which we reproduce in the appendix. It shows the number and cycle shapes of the fixed -- point codewords $c\in\mathcal{G}_{24, g}$ of weight $8, 12, 16$.

For example, $\mathcal{G}_{24, 11A}$ consists of $\mathbf{0}$, $\mathbf{1}$ and two codewords of weight $12$ with cycle shape $1\cdot 11$.

Our explicit computations in Section \ref{sec2} will rely heavily on the structure of $\mathcal{G}_{24, g}$.
\item \cite[p. 154]{Kondo} Note that $gz=z$ for $z\in \Z^{24}$ is equivalent to the following condition:
\[
\text{For all $1\leq j\leq 2k_g$, if $i,i'\in U_j$, then $z_i=z_{i'}$.}
\]
In this situation, if $i(j)$ denotes \emph{any} element of $U_j$, we have $\sum_{\ell=1}^{24}z_\ell=\sum_{j=1}^{2k_g}n_jz_{i(j)}$.
\end{enumerate}
\end{remark}
The Gram matrix $A^g\coloneqq A^{N(A_1^{24}), g}$ of $L^{N(A_1^{24}), g}$ is an even, integral, symmetric and positive -- definite matrix of rank $2k_g$. Its quadratic form is $Q_{A^g}(y)=\frac{1}{2}y^T A^{g} y$, $y\in \mathbb{R}^{2k_g}$.

We consider the classical theta function $\Theta_{N(A_1^{24}), g}$ of $L^g\coloneqq L^{N(A_1^{24}), g}$, given by 
\[
\Theta_{N(A_1^{24}), g}(\tau)\coloneqq\Theta_{A^g}(\tau)=\sum_{m\in \Z^{2k_g}}q^{Q_{A^g}(m)}=\sum_{x\in L^{g}}q^{\frac{1}{2}x^T x},
\]
which is a holomorphic modular form of weight $k_g$ with some level and character determined by $A^g$.

Similarly, one can consider the Leech lattice, which is the unique even, integral, positive -- definite and unimodular lattice of rank $24$ without roots. It may be described as \cite[pp. 131 -- 132]{ConwaySlone}
\begin{align}\label{eqLeech}
&\frac{1}{\sqrt{8}}\left\{2c+4z\big\vert c\in\mathcal{G}_{24}, z\in \Z^{24}, \sum_{\ell=1}^{24}z_\ell \equiv 0\hspace{0.1cm} ( \text{mod }2)   \right\}\cup\nonumber\\\cup&\frac{1}{\sqrt{8}}\left\{\mathbf{1}+2c+4w\big\vert c\in\mathcal{G}_{24}, w\in \Z^{24}, \sum_{\ell=1}^{24}w_\ell \equiv 1\hspace{0.1cm} ( \text{mod }2)  \right\}.
\end{align}

For any $g\in M_{24}$, the fixed -- point sublattice $L^{\text{Leech}, g}$ of the Leech lattice that is invariant under $g$, its Gram matrix $A^{\text{Leech}, g}$ and its classical theta function $\Theta_{\text{Leech}, g}\coloneqq\Theta_{A^{\text{Leech}, g}}$ have been determined by Koike \cite{Koike}, Kondo, Tasaka \cite{Kondo} and Harada, Lang \cite{Harada}, see, in particular, Remark 2.2 of \cite[p. 160]{Kondo} and \cite[p. 634]{Hohn}, \cite{Hohn2}.

The following Theorem\footnote{Private email from John F. R. Duncan to the author, May 25, 2026.} describes a relationship between $\Theta_{N(A_1^{24}), g}$ and $\Theta_{\text{Leech}, g}$.
\begin{theorem}\label{toto}
Let $g\in M_{24}$. Then we have
\begin{equation}\label{eqsusi}
\Theta_{N(A_1^{24}), g}=\Theta_{\mathrm{Leech}, g}+2\chi_g\eta_g.
\end{equation}
\end{theorem}
Using Table I of \cite[p. 154]{Koike} or Table 2 of \cite[p. 161]{Kondo}, we therefore obtain explicit expressions for $\Theta_{N(A_1^{24}), g}$.

The Theorem offers an interpretation of the Fourier coefficients of $\eta_g(\tau)=\sum_{m=0}^\infty c_{g}(m) q^m$: For $g\in M_{24}$ and $m\in\Z_{\geq 0}$, let 
\begin{align*}
a_{g}(m)&\coloneqq \vert\{x\in L^{N(A_1^{24}), g}\big\vert x^Tx=2m \}\vert,\\
b_{g}(m)&\coloneqq |\{x\in L^{\text{Leech}, g}\big\vert x^Tx=2m \}|.
\end{align*}
\begin{cor}
Let $g\in M_{24}$ and $m\in\Z_{\geq 0}$. Then we have $2\chi_g c_{g}(m)=a_{g}(m)-b_{g}(m)$.
\end{cor}
\begin{proof}
The proof follows immediately from Theorem \ref{toto} by noting $\Theta_{N(A_1^{24}), g}(\tau)=\sum_{m=0}^\infty a_{g}(m)q^m$ and $\Theta_{\text{Leech}, g}(\tau)=\sum_{m=0}^\infty b_{g}(m)q^m$.
\end{proof}

The paper is organized as follows: In the next Section, we will compute the fixed -- point sublattices $L^{N(A_1^{24}), g}$, where $g\in M_{24}$. Building on this, we will prove Theorem \ref{toto} in Section \ref{sec3}.

\section{The Fixed -- Point Sublattices $L^{N(A_1^{24}), g}$ of $N(A_1^{24})$}\label{sec2}
To begin, let us consider the conjugacy classes $[g]$ of $M_{24}$, where $\chi_g=0$. 
\subsection*{The conjugacy classes $12B$, $12A$, $10A$, $6B$, $4C$, $4A$, $2B$}
\begin{lemma}\cite[pp. 154 -- 155]{Kondo}\label{lemeleme}
Let $g\in M_{24}$ be an element without any cycles of odd length. Then we have
\begin{equation}
L^{N(A_1^{24}), g}=L^{\mathrm{Leech}, g}.
\end{equation}
\end{lemma}
\begin{proof}
Since all $n_j=|U_j|$, $1\leq j\leq 2k_g$, are even, any $z\in \Z^{24}$ that is invariant under $g$ fulfills
\[
\sum_{\ell=1}^{24}z_\ell=\sum_{j=1}^{2k_g}n_jz_{i(j)}\equiv 0\hspace{0.1cm} ( \text{mod }2).
\]
Thus, the definition of $L^{\text{Leech}, g}$ via the Leech lattice \eqref{eqLeech} simplifies to \eqref{eqs4} and we have $L^{\text{Leech}, g}=L^{N(A_1^{24}), g}$.
\end{proof}

\subsection*{The conjugacy class $21AB$} Let $[g]=3\cdot 21$. The only codewords that are invariant under $g$ are $\mathbf{0}$ and $\mathbf{1}$.
There is a numbering of the standard basis of $\mathbb{R}^{24}$ such that we can write $L^{N(A_1^{24}), 21AB}$ as\footnote{For better readability, we write $((z_1, z_1, z_1)(z_2, \dots, z_2))$ instead of $(z_1, z_1, z_1, z_2, \dots, z_2)^T$.}
\begin{align*}
L^{N(A_1^{24}), 21AB}&=\frac{1}{\sqrt{2}}\left\{c+2z\big\vert c\in\{\mathbf{0},\mathbf{1}\},  z=((z_1, z_1, z_1)(z_2, \dots, z_2))\in \Z^{24}\right\}\\
&= \Z\cdot\Bigl(-\frac{1}{\sqrt{2}}\Bigr)\cdot 2\cdot ((1, 1, 1)(0,\dots, 0))\oplus\Z\frac{1}{\sqrt{2}}\cdot \mathbf{1} 
\end{align*}
with Gram matrix 
\begin{equation}\label{eq22}
\begin{pmatrix} 6& -3\\ -3 & 12\end{pmatrix}.
\end{equation}

\subsection*{The conjugacy class $3B$} Let $[g]=3^8$. 
Without loss of generality, we may write one of the $14$ fixed -- point codewords of cycle shape $3^4$ as $c_1\coloneqq ((1, 1, 1)(1, 1, 1)(1, 1, 1)(1, 1, 1)(0, \dots, 0))$, \cite[p. 158]{Kondo}, Table \ref{Table1}.

Note that the last four $3$ -- cycles of the fixed -- point codewords of cycle shape $3^4$ must contain exactly $0, 2$ or $4$ cycles of $1$s. Furthermore, if two such codewords coincide in the last four $3$ -- cycles, they are either the same or differ by $c_1$.

Therefore, without loss of generality, the $14=2\bigl(1+\binom{4}{2}\bigr)$ fixed -- point codewords of cycle shape $3^4$ are $c_1$,
\begin{align*}
c_2&\coloneqq ((1, 1, 1)(1, 1, 1)(0, 0, 0)(0, 0, 0)(1, 1, 1)(1, 1, 1)(0, 0, 0)(0, 0, 0)),\\
c_3&\coloneqq ((1, 1, 1)(0, 0, 0)(1, 1, 1)(0, 0, 0)(1, 1, 1)(0, 0, 0)(1, 1, 1)(0, 0, 0)),\\
\mathbf{1}-(c_2+ c_3)\eqqcolon c_4&=((1, 1, 1)(0, 0, 0)(0, 0, 0)(1, 1, 1)(1, 1, 1)(0, 0, 0)(0, 0, 0)(1, 1, 1)),\\
\mathbf{1}-(c_1+c_4)\eqqcolon c_5&=((1, 1, 1)(0, 0, 0)(0, 0, 0)(1, 1, 1)(0, 0, 0)(1, 1, 1)(1, 1, 1)(0, 0, 0)),\\
\mathbf{1}-(c_1+ c_3)\eqqcolon c_6&=((1, 1, 1)(0, 0, 0)(1, 1, 1)(0, 0, 0)(0, 0, 0)(1, 1, 1)(0, 0, 0)(1, 1, 1)),\\
\mathbf{1}-(c_1+ c_2)\eqqcolon c_7&=((1, 1, 1)(1, 1, 1)(0, 0, 0)(0, 0, 0)(0, 0, 0)(0, 0, 0)(1, 1, 1)(1, 1, 1))
\end{align*}
and $\mathbf{1}-c_1, c_1+c_2=\mathbf{1}-c_7, c_1+c_3=\mathbf{1}-c_6, c_1+c_4=\mathbf{1}-c_5, c_1+c_5=\mathbf{1}-c_4, c_1+c_6=\mathbf{1}-c_3, c_1+c_7=\mathbf{1}-c_2$.
Thus, we have
\[
\mathcal{G}_{24,3B}=\{\mathbf{0}, \mathbf{1}, c_1,\dots ,c_7, \mathbf{1}-c_1, \dots,  \mathbf{1}-c_7 \}
\]
and this determines the structure of the fixed -- point sublattice $L^{N(A_1^{24}), 3B}$ by
\begin{align*}
L^{N(A_1^{24}), 3B}&=\frac{1}{\sqrt{2}}\left\{c+2z\big\vert c\in \mathcal{G}_{24, 3B},  z=((z_1, z_1, z_1)\dots(z_8, z_8, z_8)\in \Z^{24}\right\}\\
&=\Z v_1\oplus\Z v_2\oplus\dots\oplus\Z v_{8},
\end{align*}
where
\begin{align*}
v_1&\coloneqq\frac{1}{\sqrt{2}}\cdot 2\cdot ((1, 1, 1)(0, \dots, 0)),\\
v_2&\coloneqq\frac{1}{\sqrt{2}}\cdot 2\cdot ((0, 0, 0)(1, 1, 1)(0, \dots, 0)),\\
v_3&\coloneqq \frac{1}{\sqrt{2}}\cdot 2\cdot ((0, 0, 0)(0, 0, 0)(1, 1, 1)(0,\dots, 0)),\\
v_4&\coloneqq \frac{1}{\sqrt{2}}\cdot 2\cdot ((0, 0, 0)(0, 0, 0)(0, 0, 0)(0, 0, 0)(1, 1, 1)(0, \dots, 0)),\\
v_{i+4}&\coloneqq\frac{1}{\sqrt{2}}\cdot c_i,\hspace{0.5cm} 1\leq i\leq 3,\\
v_{8}&\coloneqq\frac{1}{\sqrt{2}}\cdot \mathbf{1}.
\end{align*}
Its Gram matrix 
\begin{equation}\label{eq3B}
\displaystyle
\begin{pmatrix}
6&0&0&0&3&3&3&3\\0&6&0&0&3&3&0&3\\0&0&6&0&3&0&3&3\\0&0&0&6&0&3&3&3\\3&3&3&0&6&3&3&6\\3&3&0&3&3&6&3&6\\3&0&3&3&3&3&6&6\\3&3&3&3&6&6&6&12
\end{pmatrix}\in M_8(\Z)
\end{equation}
has level $3$ and determinant $6561=3^8$.\vspace{\baselineskip}\newline

We now turn to the conjugacy classes $[g]$ of $M_{24}$, where $\chi_g\neq 0$. 
\subsection*{The conjugacy class $23AB$} Let $[g]=1\cdot 23$ (here $\chi_g=1$). 
The only codewords that are invariant under $g$ are $\mathbf{0}$ and $\mathbf{1}$. Thus, without loss of generality, we may write $L^{N(A_1^{24}), 23AB}$ as 
\begin{align*}
L^{N(A_1^{24}), 23AB}&=\frac{1}{\sqrt{2}}\left\{c+2z\big\vert c\in\{\mathbf{0},\mathbf{1}\},  z=((z_1)(z_2,\dots, z_2))\in \Z^{24}\right\}\\
&=\Z\frac{1}{\sqrt{2}}\cdot 2\cdot e_1\oplus\Z\frac{1}{\sqrt{2}}\cdot \mathbf{1}.
\end{align*}
Its Gram matrix 
\[
\begin{pmatrix} 2& 1\\ 1 & 12\end{pmatrix}\in M_2(\Z)
\]
has level $23$ and determinant $23=1\cdot 23$.

\subsection*{The conjugacy class $15AB$} Let $[g]=1\cdot 3\cdot 5\cdot 15$.
By \cite[p. 158]{Kondo}, Table \ref{Table1}, we may write the fixed -- point subcode $\mathcal{G}_{24, 15AB}$, without loss of generality, as
\[
\mathcal{G}_{24, 15AB}= \{\mathbf{0}, \mathbf{1},  c_1\coloneqq((0)(1, 1, 1)(1, 1, 1, 1, 1)(0, \dots, 0)),\mathbf{1}-c_1\}.
\]

This determines the structure of the fixed -- point sublattice $L^{N(A_1^{24}), 15AB}$ by
\begin{align*}
L^{N(A_1^{24}), 15AB}&=\frac{1}{\sqrt{2}}\left\{c+2z\big \vert c\in\mathcal{G}_{24, 15AB}, z=((z_1)(z_2, z_2, z_2)(z_3, z_3, z_3, z_3, z_3)(z_4,\dots, z_4))\in \Z^{24} \right\}\\
&=\Z v_1\oplus\Z v_2\oplus\Z v_3\oplus\Z v_4,
\end{align*}
where
\begin{align*}
v_1&\coloneqq\frac{1}{\sqrt{2}}\cdot 2\cdot e_1,
&\qquad v_2&\coloneqq\frac{1}{\sqrt{2}}\cdot 2\cdot ((0)(1, 1, 1)(0,\dots, 0)),\\
v_3&\coloneqq\frac{1}{\sqrt{2}}\cdot c_1,
&\qquad v_4&\coloneqq\frac{1}{\sqrt{2}}\cdot \mathbf{1}.
\end{align*}
Its Gram matrix 
\[
\begin{pmatrix} 2& 0&0&1\\0&6&3&3\\0 &3&4&4\\1&3&4&12 \end{pmatrix}\in M_4(\Z)
\]
has level $15$ and determinant $225=1\cdot 3\cdot 5\cdot 15$.

\subsection*{The conjugacy class $14AB$} Let $[g]=1\cdot 2\cdot 7\cdot 14$.
By \cite[p. 158]{Kondo}, Table \ref{Table1}, we may write the fixed -- point subcode $\mathcal{G}_{24, 14AB}$, without loss of generality, as
\[
\mathcal{G}_{24, 14AB}= \{\mathbf{0}, \mathbf{1},  c_1\coloneqq((1)(0, 0)(1, 1, 1, 1, 1, 1, 1)(0, \dots, 0)),\mathbf{1}-c_1\}.
\]

This determines the structure of the fixed -- point sublattice $L^{N(A_1^{24}), 14AB}$ by
\begin{align*}
L^{N(A_1^{24}), 14AB}&=\frac{1}{\sqrt{2}}\left\{c+2z\big\vert c\in \mathcal{G}_{24, 14AB},  z=((z_1)(z_2, z_2)(z_3, \dots, z_3)(z_4, \dots, z_4))\in \Z^{24} \right\}\\
&=\Z v_1\oplus\Z v_2\oplus\Z v_3\oplus\Z v_4,
\end{align*}
where
\begin{align*}
v_1&\coloneqq\frac{1}{\sqrt{2}}\cdot 2\cdot e_1,
&\qquad v_2&\coloneqq\frac{1}{\sqrt{2}}\cdot 2\cdot ((0)(1, 1)(0,\dots, 0)),\\
v_3&\coloneqq\frac{1}{\sqrt{2}}\cdot c_1,
&\qquad v_4&\coloneqq\frac{1}{\sqrt{2}}\cdot \mathbf{1}.
\end{align*}
Its Gram matrix 
\[
\begin{pmatrix} 2& 0&1&1\\0&4&0&2\\1&0&4&4\\1&2&4&12 
\end{pmatrix}\in M_4(\Z)
\]
has level $14$ and determinant $196=1\cdot 2\cdot 7\cdot 14$.

\subsection*{The conjugacy class $11A$} Let $[g]=1^2\cdot 11^2$.
By \cite[p. 158]{Kondo}, Table \ref{Table1}, we may write the fixed -- point subcode $\mathcal{G}_{24, 11A}$, without loss of generality, as
\[
\mathcal{G}_{24, 11A}\coloneqq \{\mathbf{0}, \mathbf{1},  c_1\coloneqq ((1)(0)(1,\dots, 1)(0, \dots, 0)),\mathbf{1}-c_1\}.
\]

This determines the structure of the fixed -- point sublattice $L^{N(A_1^{24}), 11A}$ by
\begin{align*}
L^{N(A_1^{24}), 11A}&=\frac{1}{\sqrt{2}}\left\{c+2z\big \vert c\in \mathcal{G}_{24, 11A},  z=((z_1)(z_2)(z_3, \dots, z_3)(z_4,\dots, z_4))\in \Z^{24}\right\}\\
&=\Z v_1\oplus\Z v_2\oplus\Z v_3\oplus\Z v_4,
\end{align*}
where
\begin{align*}
v_1&\coloneqq\frac{1}{\sqrt{2}}\cdot 2\cdot e_1,
&\qquad v_2&\coloneqq\frac{1}{\sqrt{2}}\cdot 2\cdot e_2,\\
v_3&\coloneqq\frac{1}{\sqrt{2}}\cdot c_1,
&\qquad v_4&\coloneqq\frac{1}{\sqrt{2}}\cdot \mathbf{1}.
\end{align*}
Its Gram matrix 
\[
\begin{pmatrix} 2& 0&1&1\\0&2&0&1\\1&0&6&6\\1&1&6&12 \end{pmatrix}\in M_4(\Z)
\]
has level $11$ and determinant $121=1^2\cdot 11^2$.

\subsection*{The conjugacy class $8A$}\cite[pp. 113, 116 -- 117]{Hashimoto} 
Let $[g]=1^2\cdot 2\cdot 4\cdot 8^2$.
By \cite[p. 158]{Kondo}, Table \ref{Table1}, we may write the fixed -- point subcode $\mathcal{G}_{24, 8A}$, without loss of generality, as
\[
\mathcal{G}_{24, 8A}= \{\mathbf{0}, \mathbf{1}, c_1, c_2, c_3 ,\mathbf{1}-c_1, \mathbf{1}-c_2, \mathbf{1}-c_3\},
\]
where
\begin{align*}
c_1&\coloneqq ((1)(1)(1, 1)(1, 1, 1, 1)(0,\dots, 0)(0,\dots, 0)),\\
c_2&\coloneqq ((0)(0)(0,0)(1, 1, 1, 1)(1,\dots, 1)(0,\dots, 0)),\\
c_3&\coloneqq ((0)(0)(0, 0)(1, 1, 1, 1)(0,\dots, 0)(1,\dots, 1)).
\end{align*}

This determines the structure of the fixed -- point sublattice $L^{N(A_1^{24}), 8A}$ by
\begin{align*}
L^{N(A_1^{24}), 8A}&=\frac{1}{\sqrt{2}}\left\{c+2z\big\vert c\in\mathcal{G}_{24, 8A}, z\in \Z^{24}, gz=z\right\}\\
&=\Z v_1\oplus\Z v_2\oplus\dots\oplus\Z v_6,
\end{align*}
where
\begin{align*}
v_1&\coloneqq\frac{1}{\sqrt{2}}\cdot 2\cdot e_1,
&\qquad v_2&\coloneqq\frac{1}{\sqrt{2}}\cdot 2\cdot e_2,\\
v_3&\coloneqq \frac{1}{\sqrt{2}}\cdot 2\cdot ((0)(0)(1, 1)(0,\dots, 0)),
& \qquad v_{i+3}&\coloneqq\frac{1}{\sqrt{2}}\cdot c_i, \hspace{0.5cm} 1\leq i\leq 3.
\end{align*}
Its Gram matrix 
\[
\begin{pmatrix} 2& 0&0&1&0 &0\\0&2&0&1&0 &0\\0&0&4&2&0&0\\1&1&2&4&2&2\\0 &0&0&2&6&2\\0 &0&0&2&2&6 \end{pmatrix}\in M_6(\Z)
\]
has level $8$ and determinant $512=1^2\cdot 2\cdot 4\cdot 8^2$.

\subsection*{The conjugacy class $7AB$} Let $[g]=1^3\cdot 7^3$.
By \cite[p. 158]{Kondo}, Table \ref{Table1}, the fixed -- point subcode $\mathcal{G}_{24, 7AB}$ consists of $\mathbf{0}$, $\mathbf{1}$, three codewords of cycle shape $1\cdot 7$ and their complements. Since the sum of such codewords also belongs to $\mathcal{G}_{24, 7AB}$, the three codewords of cycle shape $1\cdot 7$ cannot have $1$s in the same positions. Thus, without loss of generality, the fixed -- point subcode $\mathcal{G}_{24, 7AB}$ may be written as
\[
\mathcal{G}_{24, 7AB}= \{\mathbf{0}, \mathbf{1}, c_1, c_2, c_3 ,\mathbf{1}-c_1, \mathbf{1}-c_2, \mathbf{1}-c_3\},
\]
where
\begin{align*}
c_1&\coloneqq ((1)(0)(0)(1, \dots, 1)(0, \dots, 0)(0,\dots, 0)),\\
c_2&\coloneqq ((0)(1)(0)(0,\dots, 0)(1,\dots, 1)(0,\dots, 0)),\\
\mathbf{1}-(c_1+c_2)=c_3&\coloneqq ((0)(0)(1)(0,\dots, 0)(0,\dots, 0)(1,\dots, 1)).
\end{align*}

This determines the structure of the fixed -- point sublattice $L^{N(A_1^{24}), 7AB}$ by
\begin{align*}
L^{N(A_1^{24}), 7AB}&=\frac{1}{\sqrt{2}}\left\{c+2z\big\vert c\in \mathcal{G}_{24, 7AB}, z=((z_1)(z_2)(z_3)(z_4, \dots, z_4)\dots(z_6, \dots, z_6))\in \Z^{24}\right\}\\
&=\Z v_1\oplus\Z v_2\oplus\dots\oplus\Z v_6,
\end{align*}
where
\begin{align*}
v_i&\coloneqq\frac{1}{\sqrt{2}}\cdot 2\cdot e_i, \hspace{0.5 cm}1\leq i\leq 3,
&\qquad v_4&\coloneqq\frac{1}{\sqrt{2}}\cdot c_1,\\
v_5&\coloneqq\frac{1}{\sqrt{2}}\cdot c_2,
&\qquad v_6&\coloneqq\frac{1}{\sqrt{2}}\cdot \mathbf{1}.
\end{align*}
Its Gram matrix 
\[
\begin{pmatrix} 2& 0&0&1&0 &1\\0&2&0&0&1 &1\\0&0&2&0&0&1\\1&0&0&4&0&4\\0 &1&0&0&4&4\\1&1&1&4&4&12 \end{pmatrix}\in M_6(\Z)
\]
has level $7$ and determinant $343=1^3\cdot 7^3$.

\subsection*{The conjugacy class $6A$} Let $[g]=1^2\cdot 2^2\cdot 3^2\cdot 6^2$.
By \cite[p. 158]{Kondo}, see Table \ref{Table1}, we may write the fixed -- point subcode $\mathcal{G}_{24, 6A}$, without loss of generality, as
\[
\mathcal{G}_{24, 6A}= \{\mathbf{0}, \mathbf{1}, c_1, \dots, c_7 ,\mathbf{1}-c_1, \dots, \mathbf{1}-c_7\},
\]
where
\begin{align*}
c_1&\coloneqq ((1)(1)(0, 0)(0, 0)(1, 1, 1)(1, 1, 1)(0, \dots, 0)(0, \dots, 0)),\\
c_2&\coloneqq ((1)(0)(1, 1)(1, 1)(1, 1, 1)(0, 0, 0)(0, \dots, 0)(0, \dots, 0)),\\
c_1+c_2\eqqcolon c_3&=((0)(1)(1, 1)(1, 1)(0, 0, 0)(1, 1, 1)(0, \dots, 0)(0, \dots, 0)),\\
c_4&\coloneqq ((0)(0)(1, 1)(0, 0)(0, 0, 0)(0, 0, 0)(1, \dots, 1)(0, \dots, 0)),\\
\mathbf{1}-(c_1+c_4)\eqqcolon c_5&=((0)(0)(0, 0)(1, 1)(0, 0, 0)(0, 0, 0)(0, \dots, 0)(1, \dots, 1)),\\
c_3+c_4 \eqqcolon c_6&=((0)(1)(0, 0)(1, 1)(0, 0, 0)(1, 1, 1)(1, \dots, 1)(0, \dots, 0)),\\
c_3+c_5 \eqqcolon c_7&=((0)(1)(1, 1)(0, 0)(0, 0, 0)(1, 1, 1)(0, \dots, 0)(1, \dots, 1)).
\end{align*}

This determines the structure of the fixed -- point sublattice $L^{N(A_1^{24}), 6A}$ by
\begin{align*}
L^{N(A_1^{24}), 6A}&=\frac{1}{\sqrt{2}}\left\{c+2z\big\vert c\in\mathcal{G}_{24, 6A}, 
z\in\Z^{24}, gz=z \right\}\\
&=\Z v_1\oplus\Z v_2\oplus\dots\oplus\Z v_8,
\end{align*}
where
\begin{align*}
v_1&\coloneqq\frac{1}{\sqrt{2}}\cdot 2\cdot e_1, 
&\qquad v_2&\coloneqq\frac{1}{\sqrt{2}}\cdot 2\cdot e_2,\\
v_3&\coloneqq \frac{1}{\sqrt{2}}\cdot 2\cdot ((0)(0)(1, 1)(0,\dots, 0)),
&\qquad v_4&\coloneqq \frac{1}{\sqrt{2}}\cdot 2\cdot ((0)(0)(0, 0)(1, 1)(0, \dots, 0)),\\
v_5&\coloneqq\frac{1}{\sqrt{2}}\cdot c_1,
&\qquad v_6&\coloneqq\frac{1}{\sqrt{2}}\cdot c_2,\\
v_7&\coloneqq\frac{1}{\sqrt{2}}\cdot c_4,
&\qquad v_8&\coloneqq\frac{1}{\sqrt{2}}\cdot \mathbf{1}.
\end{align*}
Its Gram matrix 
\[
\begin{pmatrix} 2& 0&0&0&1&1&0&1\\0&2&0&0&1 &0&0&1\\0&0&4&0&0&2&2&2\\0&0&0&4&0&2&0&2\\1 &1&0&0&4&2&0&4\\1&0&2&2&2&4&1&4\\0&0&2&0&0&1&4&4\\1&1&2&2&4&4&4&12 \end{pmatrix}\in M_8(\Z)
\]
has level $6$ and determinant $1296= 1^2\cdot 2^2\cdot 3^2\cdot 6^2$.

\subsection*{The conjugacy class $5A$} Let $[g]=1^4\cdot 5^4$.
By \cite[p. 158]{Kondo}, Table \ref{Table1}, the fixed -- point subcode $\mathcal{G}_{24, 5A}$ consists of $\mathbf{0}$, $\mathbf{1}$, four codewords of cycle shape $1^3\cdot 5$, their complements and six codewords of cycle shape $1^2 \cdot 5^2$.

The four codewords of cycle shape $1^3\cdot 5$ cannot have $1$s in the same $5$ -- cycle (otherwise their sum would have weight $\leq 4$) \emph{and} their zero in the $1$ -- cycle has to occur in different positions, too. Without loss of generality, they may be written as 
\begin{align*}
c_1&\coloneqq ((0)(1)(1)(1)(1,\dots, 1)(0, \dots, 0)(0, \dots, 0)(0, \dots, 0)),\\
c_2&\coloneqq ((1)(0)(1)(1)(0, \dots, 0)(1, \dots, 1)(0, \dots, 0)(0, \dots, 0)),\\
c_3&\coloneqq ((1)(1)(0)(1)(0, \dots, 0)(0, \dots, 0)(1,\dots, 1)(0, \dots, 0)),\\
\mathbf{1}-(c_1+c_2+c_3)=c_4&\coloneqq ((1)(1)(1)(0)(0, \dots, 0)(0,\dots, 0)(0, \dots, 0)(1, \dots, 1)).
\end{align*}
The six codewords of cycle shape $1^2 \cdot 5^2$ can be constructed from these by looking at
\begin{align*}
c_1+c_2 \eqqcolon c_5&=((1)(1)(0)(0)(1, \dots, 1)(1, \dots, 1)(0, \dots, 0)(0, \dots, 0)),\\
c_1+c_3 \eqqcolon c_6&=((1)(0)(1)(0)(1, \dots, 1)(0, \dots, 0)(1, \dots, 1)(0, \dots, 0)),\\
c_1+c_4 \eqqcolon c_7&=((1)(0)(0)(1)(1, \dots, 1)(0, \dots, 0)(0, \dots, 0)(1, \dots, 1))
\end{align*}
and their complements $\mathbf{1}-c_5, \mathbf{1}-c_6, \mathbf{1}-c_7$.

We conclude that
\[
\mathcal{G}_{24, 5A}= \{\mathbf{0}, \mathbf{1}, c_1, \dots, c_7 ,\mathbf{1}-c_1, \dots, \mathbf{1}-c_7\}.
\]

This determines the structure of the fixed -- point sublattice $L^{N(A_1^{24}), 5A}$ by
\begin{align*}
L^{N(A_1^{24}), 5A}&=\frac{1}{\sqrt{2}}\left\{c+2z\big\vert c\in \mathcal{G}_{24, 5A}, z\in \Z^{24}, gz=z \right\}\\
&=\Z v_1\oplus\Z v_2\oplus\dots\oplus\Z v_8,
\end{align*}
where
\begin{align*}
v_i&\coloneqq\frac{1}{\sqrt{2}}\cdot 2\cdot e_i, \hspace{0.5 cm}1\leq i\leq 4,
&\qquad v_{j+4}&\coloneqq\frac{1}{\sqrt{2}}\cdot c_j,\hspace{0.5cm}1\leq j\leq 3,\\
v_8&\coloneqq\frac{1}{\sqrt{2}}\cdot \mathbf{1}.
\end{align*}
Its Gram matrix 
\[
\begin{pmatrix} 2& 0&0&0&0 &1&1&1\\0&2&0&0&1 &0&1&1\\0&0&2&0&1&1&0&1\\0&0&0&2&1&1&1&1\\0 &1&1&1&4&1&1&4\\1&0&1&1&1&4&1&4\\1&1&0&1&1&1&4&4\\1&1&1&1&4&4&4&12 \end{pmatrix}\in M_8(\Z)
\]
has level $5$ and determinant $625=1^4\cdot 5^4$.

\subsection*{The conjugacy class $4B$} Let $[g]=1^4\cdot 2^2\cdot 4^4$.
If two codewords of $\mathcal{G}_{24, 4B}$ coincide in all $4$ -- cycles, they are either the same or differ by the codeword $c_1$ of cycle shape $1^4\cdot 2^2$, \cite[p. 158]{Kondo}, Table \ref{Table1}. Without loss of generality, we may write it as 
\[
c_1\coloneqq  ((1)(1)(1)(1)(1, 1)(1, 1)(0, \dots, 0))
\]
and write the two fixed -- point codewords of cycle shape $4^2$ as
\begin{align*}
c_2&\coloneqq  ((0)(0)(0)(0)(0, 0)(0, 0)(1, 1, 1, 1)(1, 1, 1, 1)(0, 0, 0, 0)(0, 0, 0, 0)),\\
\mathbf{1}-(c_1+c_2)\eqqcolon c_3&= ((0)(0)(0)(0)(0, 0)(0, 0)(0, 0, 0, 0)(0, 0, 0, 0)(1, 1, 1, 1)(1, 1, 1, 1)),
\end{align*}
the $8=2\binom{4}{1}$ fixed -- point codewords of cycle shape $1^2 \cdot 2\cdot 4$ as\footnote{Note that the $1$ -- cycles of $c_8$ and $c_9$ are such that $c_4+c_8, c_5+c_9\in \mathcal{G}_{24, 4B}$, i.e. $c_4+c_8, c_5+c_9$ have cycle shape $1^4\cdot 4^2$.}
\begin{align*}
c_4&\coloneqq  ((1)(1)(0)(0)(1, 1)(0, 0)(1, 1, 1, 1)(0, 0, 0, 0)(0, 0, 0, 0)(0, 0, 0, 0)),\\
c_1+c_4\eqqcolon c_5&= ((0)(0)(1)(1)(0, 0)(1, 1)(1, 1, 1, 1)(0, 0, 0, 0)(0, 0, 0, 0)(0, 0, 0, 0)),\\
c_2+c_4\eqqcolon c_6&= ((1)(1)(0)(0)(1, 1)(0, 0)(0, 0, 0, 0)(1, 1, 1, 1)(0, 0, 0, 0)(0, 0, 0, 0)),\\
c_1+c_6\eqqcolon c_7&= ((0)(0)(1)(1)(0, 0)(1, 1)(0, 0, 0, 0)(1, 1, 1, 1)(0, 0, 0, 0)(0, 0, 0, 0)),\\
c_8&\coloneqq ((0)(0)(1)(1)(1, 1)(0, 0)(0, 0, 0, 0)(0, 0, 0, 0)(1, 1, 1, 1)(0, 0, 0, 0)),\\
c_1+c_8\eqqcolon c_9&=((1)(1)(0)(0)(0, 0)(1, 1)(0, 0, 0, 0)(0, 0, 0, 0)(1, 1, 1, 1)(0, 0, 0, 0)),\\
c_3+c_8\eqqcolon c_{10}&=((0)(0)(1)(1)(1, 1)(0, 0)(0, 0, 0, 0)(0, 0, 0, 0)(0, 0, 0, 0)(1, 1, 1, 1)),\\
c_1+c_{10}\eqqcolon c_{11}&= ((1)(1)(0)(0)(0, 0)(1, 1)(0, 0, 0, 0)(0, 0, 0, 0)(0, 0, 0, 0)(1, 1, 1, 1)),
\end{align*}
and the four fixed -- point codewords of cycle shape $1^4\cdot 4^2$ as
\begin{align*}
c_4+c_8\eqqcolon c_{12}&= ((1)(1)(1)(1)(0, 0)(0, 0)(1, 1, 1, 1)(0, 0, 0, 0)(1, 1, 1, 1)(0, 0, 0, 0)),\\
c_6+c_8\eqqcolon c_{13}&= ((1)(1)(1)(1)(0, 0)(0, 0)(0, 0, 0, 0)(1, 1, 1, 1)(1, 1, 1, 1)(0, 0, 0, 0)),\\
\mathbf{1}-(c_5+c_8)\eqqcolon c_{14}&= ((1)(1)(1)(1)(0, 0)(0, 0)(0, 0, 0, 0)(1, 1, 1, 1)(0, 0, 0, 0)(1, 1, 1, 1)),\\
\mathbf{1}-(c_7+c_8)\eqqcolon c_{15}&= ((1)(1)(1)(1)(0, 0)(0, 0)(1, 1, 1, 1)(0, 0, 0, 0)(0, 0, 0, 0)(1, 1, 1, 1)).
\end{align*}

We conclude that 
\[
\mathcal{G}_{24, 4B}=\{\mathbf{0}, \mathbf{1}, c_1,\dots, c_{15}, \mathbf{1}-c_1, \mathbf{1}-c_{15}\}.
\]

This determines the structure of the fixed -- point sublattice $L^{N(A_1^{24}), 4B}$ by
\begin{align*}
L^{N(A_1^{24}), 4B}&=\frac{1}{\sqrt{2}}\left\{c+2z\big\vert c\in\mathcal{G}_{24, 4B}, z\in\Z^{24}, gz=z\right\}\\
&=\Z v_1\oplus\Z v_2\oplus\dots\oplus\Z v_{10},
\end{align*}
where
\begin{align*}
v_i&\coloneqq\frac{1}{\sqrt{2}}\cdot 2\cdot e_i, \hspace{0.5 cm}1\leq i\leq 4,
&\qquad v_5&\coloneqq \frac{1}{\sqrt{2}}\cdot 2\cdot ((0)(0)(0)(0)(1, 1)(0, \dots, 0)),\\
v_6&\coloneqq\frac{1}{\sqrt{2}}\cdot c_1,
&\qquad v_7&\coloneqq\frac{1}{\sqrt{2}}\cdot c_2,\\
v_8&\coloneqq\frac{1}{\sqrt{2}}\cdot c_4,
&\qquad v_9&\coloneqq\frac{1}{\sqrt{2}}\cdot c_8,\\
v_{10}&\coloneqq\frac{1}{\sqrt{2}}\cdot \mathbf{1}.
\end{align*}
Its Gram matrix 
\[
\begin{pmatrix} 2& 0&0&0&0 &1&0&1&0&1\\0&2&0&0&0&1 &0&1&0&1\\0&0&2&0&0&1&0&0&1&1\\0&0&0&2&0&1&0&0&1&1\\0&0&0&0&4&2&0&2&2&2\\1&1&1&1&2&4&0&2&2&4\\0&0&0&0&0&0&4&2&0&4\\1&1&0&0&2&2&2&4&1&4\\0&0&1&1&2&2&0&1&4&4\\1&1& 1&1&2&4&4&4&4&12\end{pmatrix}\in M_{10}(\Z)
\]
has level $4$ and determinant $1024=1^4\cdot 2^2\cdot 4^4$.

\subsection*{The conjugacy class $3A$} Let $[g]=1^6\cdot 3^6$.
The six codewords of $\mathcal{G}_{24, 3A}$ of cycle shape $1^5\cdot 3$ must differ in the position of the $1$s in the $3$ -- cycle \emph{and} the zero in the $1$ -- cycle, \cite[p. 158]{Kondo}, Table \ref{Table1}. Without loss of generality, they may be written as
\begin{align*}
c_1&\coloneqq ((0)(1)(1)(1)(1)(1)(1, 1, 1)(0, \dots, 0)),\\
c_2&\coloneqq ((1)(0)(1)(1)(1)(1)(0, 0, 0)(1, 1, 1)(0, \dots, 0)),\\
c_3&\coloneqq ((1)(1)(0)(1)(1)(1)(0, 0, 0)(0, 0, 0)(1, 1, 1)(0, \dots, 0)),\\
c_4&\coloneqq ((1)(1)(1)(0)(1)(1)(0, 0, 0)(0, 0, 0)(0, 0, 0)(1, 1, 1)(0, \dots, 0)),\\
c_5&\coloneqq ((1)(1)(1)(1)(0)(1)(0, 0, 0)(0, 0, 0)(0, 0, 0)(0, 0, 0)(1, 1, 1)(0, 0, 0)),\\
\mathbf{1}-(c_1+\dots+c_5)\eqqcolon c_6&= ((1)(1)(1)(1)(1)(0)(0, 0, 0)(0, 0, 0)(0, 0, 0)(0, 0, 0)(0, 0, 0)(1, 1, 1)).
\end{align*}

Adding two of $c_1,\dots, c_6$ yields $\binom{6}{2}=15$ fixed -- point codewords $c_i+c_j$, $1\leq i<j\leq 6$, of cycle shape $1^2\cdot 3^2$, as desired.

Adding three of $c_1,\dots, c_6$ yields $\binom{6}{3}=20$ fixed -- point codewords $c_i+c_j+c_k$, $1\leq i<j<k\leq 6$, of cycle shape $1^3\cdot 3^3$, as desired.

We conclude that
\begin{align*}
\mathcal{G}_{24,3A}=\{\mathbf{0}, \mathbf{1}, c_i, \mathbf{1}-c_i, c_i+c_j, \mathbf{1}-(c_i+c_j), c_i+c_j+c_k\text{ }(1\leq i, j, k\leq 6)\}.
\end{align*}

This determines the structure of the fixed -- point sublattice $L^{N(A_1^{24}), 3A}$ by
\begin{align*}
L^{N(A_1^{24}), 3A}&=\frac{1}{\sqrt{2}}\left\{c+2z\big\vert c\in\mathcal{G}_{24, 3A}, z=((z_1)\dots(z_6)(z_7, z_7, z_7)\dots (z_{12}, z_{12}, z_{12}))\in \Z^{24} \right\}\\
&=\Z v_1\oplus\Z v_2\oplus\dots\oplus\Z v_{12},
\end{align*}
where
\begin{align*}
v_i&\coloneqq\frac{1}{\sqrt{2}}\cdot 2\cdot e_i, \hspace{0.5 cm}1\leq i\leq 6,
&\qquad v_{j+6}&\coloneqq\frac{1}{\sqrt{2}}\cdot c_j,  \hspace{0.5 cm}1\leq j\leq 5,\\
v_{12}&\coloneqq\frac{1}{\sqrt{2}}\cdot \mathbf{1}.
\end{align*}
Its Gram matrix 
\[
\begin{pmatrix}
2&0&0&0&0&0&0&1&1&1&1&1\\ 0&2&0&0&0&0&1&0&1&1&1&1\\ 0&0&2&0&0&0&1&1&0&1&1&1\\ 0&0&0&2&0&0&1&1&1&0&1&1\\ 0&0&0&0&2&0&1&1&1&1&0&1\\ 0&0&0&0&0&2&1&1&1&1&1&1\\ 0&1&1&1&1&1&4&2&2&2&2&4\\ 1&0&1&1&1&1&2&4&2&2&2&4\\ 1&1&0&1&1&1&2&2&4&2&2&4\\ 1&1&1&0&1&1&2&2&2&4&2&4\\ 1&1&1&1&0&1&2&2&2&2&4&4\\ 1&1&1&1&1&1&4&4&4&4&4&12
\end{pmatrix}\in M_{12}(\Z)
\]
has level $3$ and determinant $729=1^6\cdot 3^6$.

\subsection*{The conjugacy class $2A$} Let $[g]=1^8\cdot 2^8$.
Note that if two codewords of $\mathcal{G}_{24, 2A}$ coincide in all $2$ -- cycles, they are either the same or differ by the codeword $c_1$ of cycle shape $1^8$, \cite[p. 158]{Kondo}, Table \ref{Table1}. Without loss of generality, it may be written as 
\[
c_1\coloneqq ((1)(1)(1)(1)(1)(1)(1)(1)(0, \dots, 0)).
\]
Thus, to obtain the $56$ fixed -- point codewords of cycle shape $1^4\cdot 2^2$, we must consider all $\binom{8}{2}=28$ possible pairs of $2$ -- cycles: Without loss of generality, $7$ of them may be written as
\begin{align*}
c_2&\coloneqq ((1)(1)(1)(1)(0)(0)(0)(0)(1, 1)(1, 1)(0, \dots, 0)),\\
c_3&\coloneqq ((1)(1)(0)(0)(1)(1)(0)(0)(1, 1)(0, 0)(1, 1)(0, \dots, 0)),\\
c_4&\coloneqq ((1)(1)(0)(0)(0)(0)(1)(1)(1, 1)(0, 0)(0, 0)(1, 1)(0, \dots, 0)),\\
c_5&\coloneqq ((1)(0)(1)(0)(1)(0)(1)(0)(1, 1)(0, 0)(0, 0)(0, 0)(1, 1)(0, \dots, 0)),\\
c_6&\coloneqq ((1)(0)(1)(0)(0)(1)(0)(1)(1, 1)(0, 0)(0, 0)(0, 0)(0, 0)(1, 1)(0, 0)(0, 0)),\\
c_7&\coloneqq ((1)(0)(0)(1)(1)(0)(0)(1)(1, 1)(0, 0)(0, 0)(0, 0)(0, 0)(0, 0)(1, 1)(0, 0)),\\
\mathbf{1}-(c_2+\dots + c_7)=c_8&\coloneqq ((1)(0)(0)(1)(0)(1)(1)(0)(1, 1)(0, 0)(0, 0)(0, 0)(0, 0)(0, 0)(0, 0)(1, 1)),
\end{align*}
where the $1$ -- cycles are such that $c_i+c_j\in \mathcal{G}_{24, 2A}$, $2\leq i<j\leq 8$, i.e.  $c_i+c_j$ has cycle shape $1^4\cdot 2^2$.
Thus, 
\[
\{c_i\vert 2\leq i\leq 8\}\cup\{c_1+c_i\vert 2\leq i\leq 8\}\cup
\{c_i+c_j\vert 2\leq i<j\leq 8\}\cup\{c_1+c_i+c_j\vert 2\leq i<j\leq 8\}
\]
consists of $56$ fixed -- point codewords of cycle shape $1^4\cdot 2^2$, as desired.

By inspection of the $\binom{7}{3}=35$ fixed -- point codewords $c=c_i+c_j+c_k$, $2\leq i<j<k\leq 8$, we see that $7$ codewords have cycle shape $1^8\cdot 2^4$.
Together with $\mathbf{1}-(c_1+c)$, we obtain $2\cdot 7=14$ fixed -- point codewords of cycle shape $1^8\cdot 2^4$, as desired.

The remaining $28$ fixed -- point codewords $c$ have cycle shape $1^4\cdot 2^4$. Together with $c_1+c, \mathbf{1}-c, \mathbf{1}-(c_1+c)$, we obtain $4\cdot 28=112$ fixed -- point codewords of cycle shape $1^42^4$, as desired.

Therefore, $\mathcal{G}_{24, 2A}$ is spanned by $\mathbf{1}, c_1, \dots, c_7$.

This determines the structure of the fixed -- point sublattice $L^{N(A_1^{24}), 2A}$ by
\begin{align*}
L^{N(A_1^{24}), 2A}&=\frac{1}{\sqrt{2}}\left\{c+2z\big\vert c\in\mathcal{G}_{24, 2A}, z=((z_1)\dots(z_8)(z_9, z_9)\dots (z_{16}, z_{16}))\in \Z^{24} \right\}\\
&=\Z v_1\oplus\Z v_2\oplus\dots\oplus\Z v_{16},
\end{align*}
where
\begin{align*}
v_i&\coloneqq\frac{1}{\sqrt{2}}\cdot 2\cdot e_i, \hspace{0.5cm}1\leq i\leq 7,
&\qquad v_8&\coloneqq \frac{1}{\sqrt{2}}\cdot 2\cdot ((0)\dots (0)(1, 1)(0,\dots, 0)),\\
v_{j+8}&\coloneqq \frac{1}{\sqrt{2}}\cdot c_j, \hspace{0.5cm}1\leq j\leq 7,
&\qquad v_{16}&\coloneqq \frac{1}{\sqrt{2}}\cdot\mathbf{1}.
\end{align*}
Its Gram matrix 
\[
\begin{pmatrix}
2&0&0&0&0&0&0&0&1&1&1&1&1&1&1&1\\0&2&0&0&0&0&0&0&1&1&1&1&0&0&0&1\\0&0&2&0&0&0&0&0&1&1&0&0&1&1&0&1\\0&0&0&2&0&0&0&0&1&1&0&0&0&0&1&1\\0&0&0&0&2&0&0&0&1&0&1&0&1&0&1&1\\0&0&0&0&0&2&0&0&1&0&1&0&0&1&0&1\\0&0&0&0&0&0&2&0&1&0&0&1&1&0&0&1\\0&0&0&0&0&0&0&4&0&2&2&2&2&2&2&2\\
1&1&1&1&1&1&1&0&4&2&2&2&2&2&2&4\\1&1&1&1&0&0&0&2&2&4&2&2&2&2&2&4\\1&1&0&0&1&1&0&2&2&2&4&2&2&2&2&4\\1&1&0&0&0&0&1&2&2&2&2&4&2&2&2&4\\1&0&1&0&1&0&1&2&2&2&2&2&4&2&2&4\\1&0&1&0&0&1&0&2&2&2&2&2&2&4&2&4\\1&0&0&1&1&0&0&2&2&2&2&2&2&2&4&4\\1&1&1&1&1&1&1&2&4&4&4&4&4&4&4&
12\end{pmatrix}\in M_{16}(\Z)
\]
has level $2$ and determinant $256=1^8\cdot 2^8$.

\subsection*{The conjugacy class $1A$} Let $[g]=1^{24}$ be the neutral element.

Since all vectors are invariant under the neutral element, this is the trivial case $L^{N(A_1^{24}), 1A}=N(A_1^{24})$.

\section{The Proof of Theorem \ref{toto}}\label{sec3}
To begin, let us consider the conjugacy classes $[g]$ of $M_{24}$, where $\chi_g=0$. 
\subsection*{The conjugacy classes $12B$, $12A$, $10A$, $6B$, $4C$, $4A$, $2B$ (here $\chi_g=0)$} Lemma \ref{lemeleme} already establishes \eqref{eqsusi} for the conjugacy classes considered because they do not contain any cycles of odd length, in which case we have $\chi_g=0$. 

\subsection*{The conjugacy class $21AB$ (here $\chi_{21AB}=0$)} In Section \ref{sec2}, we computed the Gram matrix \eqref{eq22} of $L^{N(A_1^{24}), 21AB}$. By \cite[p. 634]{Hohn}, \cite[p. 7]{Hohn2}, $L^{\text{Leech}, 21AB}$ has the same Gram matrix. Therefore, their theta functions coincide, which proves equation \eqref{eqsusi} for $[g]=21AB$.
\subsection*{The conjugacy class $3B$ (here $\chi_{3B}=0$)}
The Gram matrix $A^{N(A_1^{24}), 3B}$ of $L^{N(A_1^{24}), 3B}$ is given by \eqref{eq3B}, whereas 
\begin{equation*}
A^{\text{Leech}, 3B}=
\displaystyle
\begin{pmatrix}
6&-3&3&-3&-3&3&-3&-3\\-3&6&-3&0&3&-3&0&0\\3&-3&6&0&0&0&-3&-3\\-3&0&0&6&3&0&3&3\\-3&3&0&3&6&-3&0&0\\3&-3&0&0&-3&6&0&0\\-3&0&-3&3&0&0&6&3\\-3&0&-3&3&0&0&3&6
\end{pmatrix}\in M_8(\Z)
\end{equation*}
is the Gram matrix of $L^{\text{Leech}, 3B}$ by \cite[p. 634]{Hohn}, \cite[p. 2]{Hohn2}. These matrices are equivalent, \cite{Sage}, since we have $A^{\text{Leech}, 3B}=U^T\cdot A^{N(A_1^{24}), 3B}\cdot U$ for 
\begin{equation*}
U\coloneqq
\displaystyle
\begin{pmatrix}
0&  0&  0& -1&  0& -1& -1& -1\\
0  &0  &0  &0  &0 & 0 & 0 &-1\\
0 & 0&  0&  0&  0&  0& -1&  0\\
0 & 0 & 0 & 0 & 0 &-1 & 0 & 0\\
0  &0 & 0 & 1 & 1  &0  &1 & 1\\
 0 & 1 &-1 & 0 & 0 & 1 & 0 & 1\\
 1& -1&  0&  0& -1 & 2 & 1 & 0\\
-1 & 0 & 0 & 0 & 0 &-1 & 0 & 0
\end{pmatrix}\in \text{GL}_8(\Z).
\end{equation*}
Therefore, their theta functions coincide, which proves equation \eqref{eqsusi} for $[g]=3B$.
\vspace{\baselineskip}\newline

To address the conjugacy classes $[g]$ of $M_{24}$, where $\chi_g\neq 0$, we begin by recalling some facts.
\begin{lemma}\label{lemmer}\cite[pp. 81, 87]{Ebeling}
Let $k\in \mathbb{N}$ and let $A\in M_{2k}(\Z)$ be an even, integral, symmetric and positive -- definite matrix with level $N$ and quadratic form $Q_A$. Set $D\coloneqq (-1)^{k}\det(A)$. Then we have
\[
\Theta_A\in M_{k}(\Gamma_0(N),(\tfrac{D}{\cdot})).
\]
Furthermore, for $\gamma=
\begin{psmallmatrix} a&b\\c&d \end{psmallmatrix}
\in \mathrm{SL}_2(\Z)$, where $c\neq 0$, we have
\[
\bigl(\Theta_{A}\big\vert_{k} \gamma\bigr)(\tau)=\frac{(-i)^k}{c^k\sqrt{\det(A)}}S_{A}(\tfrac{a}{c})+\mathcal{O}(q^{1/N}),
\]
where
\[
S_{A}(\tfrac{a}{c})\coloneqq \sum_{\mu\in\Z^{2k}/c\Z^{2k}}e^{2\pi i \tfrac{a}{c}Q_A(\mu)}.
\]
\end{lemma}
To describe the periodicity of holomorphic modular forms with non -- trivial Dirichlet character at cusps in more detail, we introduce the \emph{extended width}, \cite[p. 5]{Aris}.
\begin{definition}
Let $\chi$ be a Dirichlet character modulo $N$ with conductor $M$. For a cusp $\frac{a}{c}\in \mathbb{Q}\cup\{i\infty\}$ of $\Gamma_0(N)$ with width $w(\tfrac{a}{c})$, where $\gcd(a,c)=1$, the \emph{extended width} $\delta(\tfrac{a}{c})$ is defined by 
\[
\delta(\tfrac{a}{c})\coloneqq w(\tfrac{a}{c})\frac{M}{\gcd(c \cdot w(\tfrac{a}{c}),M)}.
\]
\end{definition}

\begin{example}
\begin{enumerate}
\item For the trivial Dirichlet character modulo $N$, we have $\delta(\tfrac{a}{c})=w(\tfrac{a}{c})$.
\item We have $\delta(i\infty)=w(i\infty)=1$.
\item We consider more examples in the following Table \ref{Table474}:
\begin{table}[H]
\centering
\resizebox{\textwidth}{!}{
\begin{tblr}
{
colspec = {c c c c c c c c c c c c c}, 
vline{2-13} = {1-22}{},
hline{2-4},
}
$N$ &$23$  &$15$&$14$  &$11$&$8$ &$7$&$6$ &$5$&$4$&$3$&$2$&$1$\\
$\chi$&$(\tfrac{-23}{\cdot})$  &$1$&$1$  &$1$&$(\tfrac{-2}{\cdot})$ &$(\tfrac{-7}{\cdot})$&$1$ &$1$&$(\tfrac{-1}{\cdot})$&$1$&$1$&$1$\\
cusp $s$ &$0$  &$0$, $\tfrac{1}{5}$, $\tfrac{1}{3}$&$0$, $\tfrac{1}{7}$, $\tfrac{1}{2}$  &$0$&$0$, $\tfrac{1}{4}$, $\tfrac{1}{2}$    &$0$&$0$, $\tfrac{1}{3}$, $\tfrac{1}{2}$&$0$&$0$, $\tfrac{1}{2}$&$0$&$0$&/\\  
$\delta(s)$ &$23$  &$15$, $3$, $5$&$14$, $2$, $7$  &$11$&$8$, $2$, $4$&$7$&$6$, $2$, $3$&$5$&$4$, $2$&$3$&$2$&/\\
\end{tblr}
}			
\caption{\label{Table474}The extended width $\delta(s)$ at non -- infinite cusps $s$ of $\Gamma_0(N)$}
\end{table}
\end{enumerate}
\end{example}

\begin{lemma}\label{lem0}\cite[p. 6]{Aris}
Let $k\in \Z$, let $\chi$ be a Dirichlet character modulo $N$ with conductor $M$, let $f\in M_{k}(\Gamma_0(N),\chi)$ and let $\gamma=\begin{psmallmatrix} a& b\\ c & d\end{psmallmatrix}\in \mathrm{SL}_2(\Z)$. Then $f|_k \gamma$ is $\delta(\tfrac{a}{c})$ -- periodic.
\end{lemma}

Let $g\in M_{24}$ be as in \eqref{eq1}. Let $n_g\coloneqq \text{ord}(g)$ be its order and let $n_1n_2\cdots n_{2k_g}$ be its cycle shape. 
By examining the results of Section \ref{sec2} and comparing them with \cite[p. 634]{Hohn}, \cite{Hohn2}, we obtain the following Proposition.
\begin{prop}\label{345}
Let $g\in M_{24}$, where $\chi_g\neq 0$. Then the Gram matrices $A^{N(A_1^{24}),g}$ of $L^{N(A_1^{24}), g}$ and $A^{\mathrm{Leech},g}$ of $L^{\mathrm{Leech}, g}$ are even, integral, symmetric and positive -- definite matrices of the same rank $2k_g$, level $n_g$ and determinant $n_1\cdot n_2\cdots n_{2k_g}$.
\end{prop}
\begin{cor}\label{45}
Let $g\in M_{24}$, where $\chi_g\neq 0$, and set $D_g\coloneqq(-1)^{k_g}\cdot n_1\cdot n_2\cdots n_{2k_g}$. Then we have 
\begin{align*}
\Theta_{N(A_1^{24}), g}-\Theta_{\mathrm{Leech}, g}\in S_{k_g}(\Gamma_0(n_g),(\tfrac{D_g}{\cdot})).
\end{align*}
\end{cor}
\begin{proof}
Note that $\Theta_{N(A_1^{24}), g}, \Theta_{\text{Leech}, g}\in M_{k_g}(\Gamma_0(n_g),(\tfrac{D_g}{\cdot}))$ by Lemma \ref{lemmer} and Proposition \ref{345}.

Using \cite{Sage}, we may check that 
\begin{equation}\label{eqff}
S_{A^{N(A_1^{24}),g}}(\tfrac{a}{c})=S_{A^{\text{Leech},g}}(\tfrac{a}{c})
\end{equation}
holds for all conjugacy classes $[g]$ considered and all non -- infinite cusps $\tfrac{a}{c}$ of $\Gamma_0(n_g)$. The values are summarized in Table \ref{Table44}. Since $A^{N(A_1^{24}),g}$ and $A^{\text{Leech},g}$ also have the same determinant by Proposition \ref{345}, we conclude from Lemma  \ref{lemmer} that the constant terms of the Fourier expansions of $\Theta_{N(A_1^{24}), g}\big\vert_{k_g} \gamma$ and $\Theta_{\text{Leech}, g}\big\vert_{k_g}\gamma$, where $\gamma\in \text{SL}_2(\Z)$, coincide. This proves the Corollary.
\end{proof}

\begin{table}[H]
\centering
\resizebox{\textwidth}{!}{
\begin{tblr}
{
colspec = {c c c c c c c c c c c c c}, 
vline{2-13} = {1-22}{},
hline{2-3},
}
$[g]$ &$23AB$  &$15AB$&$14AB$  &$11A$&$8A$ &$7AB$&$6A$ &$5A$&$4B$&$3A$&$2A$&$1A$\\
cusp $s$ &$0$  &$0$, $\tfrac{1}{5}$, $\tfrac{1}{3}$&$0$, $\tfrac{1}{7}$, $\tfrac{1}{2}$  &$0$&$0$, $\tfrac{1}{4}$, $\tfrac{1}{2}$    &$0$&$0$, $\tfrac{1}{3}$, $\tfrac{1}{2}$&$0$&$0$, $\tfrac{1}{2}$&$0$&$0$&/\\  
value \eqref{eqff}&$1$  &$1$, $-125$, $27$ &$1$, $-343$, $8$  &$1$&$1$, $0$, $0$&$1$&$1$, $729$, $64$&$1$&$1$, $0$&$1$&$1$&/\\
\end{tblr}
}			
\caption{\label{Table44}The value \eqref{eqff} at non -- infinite cusps $s$ of $\Gamma_0(n_g)$}
\end{table}

We observe that the $\eta$ -- product $\eta_g$ has the same weight, level and character as $\Theta_{N(A_1^{24}), g}$ and $\Theta_{\text{Leech}, g}$, \cite[pp. 93 -- 94]{Dumm}:
\[
\eta_g\in S_{k_g}(\Gamma_0(n_g),(\tfrac{D_g}{\cdot})).
\]

The following Table \ref{Table3} presents the non -- infinite cusps $s$ of $\Gamma_0(n_g)$ together with the order $\tfrac{1}{\widetilde{w}(s)}$ of $\eta_g$ at $s$. The order may be explicitly calculated using \cite[p. 34]{koh}
\[
\ord\bigl(\eta(m\tau), \frac{a}{c}\bigr)=\frac{1}{24m}\bigl(\gcd(c,m)\bigr)^2, \hspace{0.5cm}\text{where }m\in\mathbb{N}, c\neq 0, \gcd(a,c)=1.
\]

\begin{table}[H]
\centering
\resizebox{\textwidth}{!}{
\begin{tblr}
{
colspec = {c c c c c c c c c c c c c}, 
vline{2-13} = {1-22}{},
hline{2-3},
}
$[g]$ &$23AB$  &$15AB$&$14AB$  &$11A$&$8A$ &$7AB$&$6A$ &$5A$&$4B$&$3A$&$2A$&$1A$\\
cusp $s$ &$0$  &$0$, $\tfrac{1}{5}$, $\tfrac{1}{3}$&$0$, $\tfrac{1}{7}$, $\tfrac{1}{2}$  &$0$&$0$, $\tfrac{1}{4}$, $\tfrac{1}{2}$    &$0$&$0$, $\tfrac{1}{3}$, $\tfrac{1}{2}$&$0$&$0$, $\tfrac{1}{2}$&$0$&$0$&/\\  
$\widetilde{w}(s)$ &$23$  &$15$, $3$, $5$&$14$, $2$, $7$  &$11$&$8$, $2$, $4$&$7$&$6$, $2$, $3$&$5$&$4$, $2$&$3$&$2$&/\\
\end{tblr}
}			
\caption{\label{Table3}The order $\tfrac{1}{\widetilde{w}(s)}$ of $\eta_g$ at non -- infinite cusps $s$ of $\Gamma_0(n_g)$}
\end{table}
\begin{example}
We have $\widetilde{w}(i\infty)=1$.
\end{example}
By inspecting Table \ref{Table474} and \ref{Table3}, we obtain the following Lemma.
\begin{lemma}
Let $g\in M_{24}$, where $\chi_g\neq 0$. Let $s\in \mathbb{Q}\cup\{i\infty\}$ be a cusp of $\Gamma_0(n_g)$ and consider the Dirichlet character $(\tfrac{D_g}{\cdot})$. Then we have $\widetilde{w}(s)=\delta(s)$.
\end{lemma}
It follows that
\[
f\coloneqq \frac{\Theta_{N(A_1^{24}), g}-\Theta_{\text{Leech}, g}}{\eta_g}\in M_0(\Gamma_0(n_g))=\mathbb{C}
\]
is constant. Using 
\begin{align*}
\eta_{g}(\tau)&=q+\mathcal{O}(q^2),\\
\Theta_{N(A_1^{24}), g}(\tau)&=1+2\chi_g \cdot q+\mathcal{O}(q^2),\\
\Theta_{\text{Leech}, g}(\tau)&=1+0\cdot q+\mathcal{O}(q^2),
\end{align*}
we obtain $f=2\chi_g$, as desired.
\vspace{\baselineskip}

Thus, we have finally established the proof of Theorem \ref{toto}.
\newpage
\appendix\section{\\The Fixed -- Point Subcode $\mathcal{G}_{24, g}$}
\begin{table}[H]
\centering
\resizebox{\textwidth}{!}{
\begin{tblr}
{
colspec = {c c c c c}, 
vline{2-5} = {1-22}{},
hline{2-22},
}
$[g]$ & cycle shape &$k_g$& $\chi_g$ & Fixed -- Point Subcode $\mathcal{G}_{24, g}$  \\
$1A$   & $1^{24}$  &$12$ & $24$    & $1+759+2576+759+1$     \\  
$2A$ & $1^{8}2^8$	&$8$&$8$ &$\makecell{1+\{1^8+14(2^4)+56(1^42^2)\}+\\+112\{1^42^4\}+\{2^8+14(1^82^4)+56(1^42^6)\}+1}$\\
$3A$&$1^63^6$	&$6$	&$6$&$\makecell{1+\{6(1^53)+15(1^23^2)\}+\\+20\{1^33^3\}+\{6(1\cdot 3^5)+15(1^43^4)\}+1}$\\
$4B$&$1^4 2^2 4^4$	&$5$	&$4$&$\makecell{1+\{1^42^2+2(4^2)+8(1^22\cdot 4)\}+\{4(1^44^2)+4(2^24^2)\}+\\+\{4^4+2(1^42^24^2)+8(1^22\cdot 4^3)\}+1}$\\
$5A$&$1^45^4$	&$4$	&$4$&$1+4(1^35)+6(1^25^2)+4(1\cdot 5^3)+1$\\
$6A$&$1^22^23^26^2$		&$4$&$2$&$\makecell{1+\{1^23^2+2(1\cdot2^23)+2(2\cdot 6)\}+\\+4(1\cdot 2\cdot 3\cdot 6)+\{2^26^2+2(1\cdot 3\cdot 6^2)+2(1^22\cdot 3^2 6)\}+1}$\\
$7AB$&$1^3 7^3$		&$3$	&$3$&$1+3(1\cdot 7)+0+3(1^27^2)+1$\\
$8A$&$1^2 2\cdot 4\cdot 8^2$			&$3$&$2$&$1+(1^22\cdot 4)+\{2(4\cdot 8)+2(1^22\cdot 8)\}+(8^2)+1$\\
$11A$&$1^2 11^2$			&$2$&$2$&$1+0+2(1\cdot 11)+0+1$\\
$14AB$&$1\cdot 2\cdot  7\cdot 14$		&$2$	&$1$&$1+(1\cdot 7)+0+(2\cdot 14)+1$\\
$15AB$&$1\cdot 3\cdot 5\cdot 15$		&$2$&$1$	&$1+(3\cdot 5)+0+(1\cdot 15)+1$\\
$23AB$&$1\cdot 23$			&$1$&$1$&$1+0+0+0+1$\\
$2B $& $2^{12}$ 	&$6$	&$0$&$1+15(2^4)+32(2^6)+15(2^8)+1$\\
$3B$&$3^8$		&$4$&$0$&$1+0+14(3^4)+0+1$\\
$4A$& $2^4 4^4$	&$4$	&$0$&$1+\{2^4+6(4^2)\}+0+\{4^4+6(2^44^2)\}+1$\\
$4C$&$4^6$		&$3$&$0$&$1+3(4^2)+0+3(4^4)+1$\\
$6B$&$6^4$		&$2$&$0$&$1+0+2(6^2)+0+1$\\
$10A$&$2^210^2$		&$2$&$0$&$1+0+2(2\cdot 10)+0+1$\\
$12A$&$2\cdot 4\cdot 6\cdot 12$		&$2$	&$0$&$1+(2\cdot 6)+0+(4\cdot 12)+1$\\
$12B$&$12^2$		&$1$	&$0$&$1+0+0+0+1$\\
$21AB$&$3\cdot 21$			&$1$&$0$&$1+0+0+0+1$ 
\end{tblr}
}			
\caption{\label{Table1}\cite[pp. 157 -- 158]{Kondo} The Fixed -- Point Subcode $\mathcal{G}_{24, g}$}
\end{table}
For each of the $26$ conjugacy classes $[g]$ of $M_{24}$, named as in \cite{Atlas}, we list the number of disjoint cycles which is given by $2k_g$. $\chi_g$ is the number of cycles of length $1$. The last column presents the structure of the fixed -- point subcode $\mathcal{G}_{24, g}$ by giving the number and cycle shapes of the fixed -- point codewords of weight $8, 12, 16$.

\subsection*{Acknowledgments}
The author is grateful to Sander Zwegers for suggesting this topic and for his valuable guidance.
The author would also like to thank John F. R. Duncan for bringing equation \eqref{eqsusi} to his attention and for valuable comments on this topic.


\end{document}